\documentclass[11pt, reqno]{amsart}

\usepackage[T1]{fontenc}
\usepackage[utf8]{inputenc}
\usepackage{lmodern}
\usepackage{amsmath,amssymb,amsthm,mathtools}
\usepackage{enumitem}
\usepackage{booktabs}
\usepackage{array}
\usepackage{hyperref}
\usepackage[margin=30mm]{geometry}
\usepackage{comment}

\hypersetup{
  colorlinks=true,
  linkcolor=blue,
  citecolor=blue,
  urlcolor=blue
}

\usepackage{aliascnt}
\usepackage[nameinlink,capitalise]{cleveref}

\theoremstyle{plain}
\newtheorem{theorem}{Theorem}[section]

\newtheorem*{mainthmA}{Theorem A}
\newtheorem*{mainthmB}{Theorem B}
\newtheorem*{mainthmC}{Theorem C}

\newaliascnt{proposition}{theorem}
\newtheorem{proposition}[proposition]{Proposition}
\aliascntresetthe{proposition}

\newaliascnt{lemma}{theorem}

\aliascntresetthe{lemma}

\newaliascnt{corollary}{theorem}

\aliascntresetthe{corollary}

\newaliascnt{question}{theorem}

\aliascntresetthe{question}

\theoremstyle{definition}
\newaliascnt{definition}{theorem}
\newtheorem{definition}[definition]{Definition}
\aliascntresetthe{definition}

\newaliascnt{example}{theorem}
\newtheorem{example}[example]{Example}
\aliascntresetthe{example}

\newaliascnt{remark}{theorem}

\aliascntresetthe{remark}

\newcommand{\Z}{\mathbb{Z}}

\newcommand{\id}{\operatorname{id}}
\newcommand{\Aut}{\operatorname{Aut}}
\newcommand{\radn}{\operatorname{rad}}

\newcommand{\set}[1]{\left\{#1\right\}}

\newcommand{\invcirc}[1]{#1^{\circ}}
\newcommand{\Qnm}{Q(n,m)}
\newcommand{\mul}{\circ}
\newcommand{\add}{+}

\newcommand{\skb}{(X,\add,\mul)}

\begin{document}

\title{On quandles obtained from skew braces}
\author{Mirei Itabashi}
\address{Department of Mathematics, Ochanomizu University}  
\date{\today}

\maketitle

\begin{abstract}
Skew braces provide an algebraic framework for constructing non-degenerate
set-theoretic solutions of the Yang--Baxter equation, and the derived
solution of such a solution carries a quandle structure.
In this paper we study the quandles obtained from the derived solutions of
$z$-deformations of skew braces.
We prove that such a quandle is a twisted conjugation quandle over the
additive group of the skew brace, and an Alexander quandle in the case of a
brace; in particular, when the additive group is cyclic, the resulting
quandle is a cyclic linear quandle.
We then solve the inverse problem, characterizing the cyclic linear
quandles that arise in this way in terms of a system of congruences, and we
determine the multiplicative groups of the braces produced by the resulting
standard construction.
\end{abstract}



\section{Introduction}

Set-theoretic solutions of the Yang--Baxter equation have been studied as algebraic structures underlying the quantum Yang--Baxter equation.  In particular, they provide a rich connection between the Yang--Baxter equation and several algebraic structures, including racks, quandles, and (skew) braces.

Braces were introduced by Rump \cite{Rump2007} in the study of involutive set-theoretic solutions of the Yang--Baxter equation.  Skew braces, introduced by Guarnieri and Vendramin \cite{GuarnieriVendramin2017}, generalize braces and provide an algebraic framework for non-involutive solutions.  Thus, skew braces have become an important source of set-theoretic solutions of the Yang--Baxter equation.

Quandles, introduced independently by Joyce \cite{Joyce1982} and Matveev \cite{Matveev1984}, axiomatize the algebraic behavior of arcs under the Reidemeister moves, and they also give rise to set-theoretic solutions of the Yang--Baxter equation.

The aim of this paper is to investigate this relationship between skew braces and quandles. More precisely, we study the quandle structures induced by the derived solutions of $z$-deformations of skew braces. Doikou, Rybo{\l}owicz and Stefanelli \cite{DoikouRybolowiczStefanelli2024} showed that a quandle can be constructed from the derived solution associated with such a deformation. Our first two  theorems give a structural description of these derived quandles, clarifying how their quandle operations are determined by the underlying skew brace and the choice of $z$. These are stated as follows.

\begin{mainthmA}
Let $\skb$ be a skew brace and let $z \in X$ be $u$-distributive.  The quandle obtained from the derived solution of the $z$-deformation $r_z$ is a twisted conjugation quandle over the additive group $(X,+)$.  In particular, if $\skb$ is a brace, then the resulting quandle is an Alexander quandle.
\end{mainthmA}

Let $Q(n,m)$ denote the following cyclic linear quandle
\[
  Q(n,m)=\Z_n[t^{\pm1}]/(t-m), \qquad x*y=mx+(1-m)y,
\]
where $m\in (\mathbb{Z}/n\mathbb{Z})^\times$. 

\begin{mainthmB}
Let $\skb$ be a brace whose additive group is identified with $C_n$.  If $z\in X$ is $u$-distributive, then the quandle obtained from the $z$-deformation is isomorphic to
\[
  Q(n,m_z)=\Z_n[t^{\pm1}]/(t-m_z),
  \qquad m_z=-z+1\circ z,
\]
where $1$ denotes the standard generator of $C_n$, or equivalently the multiplicative identity of the ring $\mathbb{Z}/n\mathbb{Z}$.
\end{mainthmB}

The next result is a realization problem suggested by Theorem B, construction of skew braces giving rise to a specific  quandle.  We determine when this cyclic linear quandle can arise from the derived quandle construction for a  brace whose additive group is $C_n$.

\begin{mainthmC}
Let $m\in (\mathbb{Z}/n\mathbb{Z})^\times$.  The cyclic linear quandle $Q(n,m)$ is exactly realized by a $z$-deformation of a  brace with additive group $C_n$ if and only if 
there exist $z \in C_n$ and the map
\[
\ell \colon C_n \longrightarrow (\mathbb{Z}/n\mathbb{Z})^\times
\]
satisfying the system of equations
\begin{align*}
\ell(a \add \ell(a)b) &\equiv \ell(a)\ell(b) \pmod{n},  \\
(\ell(a) - 1)z &\equiv (m - 1)a \pmod{n} 
\end{align*}
for all $a, b \in C_n$. 
\end{mainthmC}

Theorem C is proved in \cref{sec:general_left_braces}.
The sufficiency part of Theorem C is constructive. The operation
\[
  a\circ b=a+\ell(a)b \qquad (a,b\in C_n),
\]
together with the usual addition, turns $C_n$ into a brace. Then $Q(n,m)$ is realized from this skew brace.  If $\ell$ is of the form $\ell(a) =1+ (m-1)a$, we call the corresponding construction the standard construction. 
In this case the multiplicative group is cyclic, except when $4 \mid n$ and $m \equiv 3 \pmod 4$, where it is $C_{n/2}\times C_2$; this follows from Rump’s classification of braces with cyclic additive group \cite{Rump2007cyclic}, and is recorded in Section 5.

The paper is organized as follows.  In \cref{sec:prelim} we recall skew braces, $z$-deformations and quandles. 
In \cref{sec:construct_qdl} we prove Theorems A and B. 
In \cref{sec:general_left_braces} we prove the cyclic realization theorem (Theorem C) and in \cref{sec:the_multiplicative_group_of_the_standard_construction} the multiplicative-group classification for the standard construction (\cref{prop:multgroup}).

\section{Preliminaries}\label{sec:prelim}

\subsection{Skew braces}
In this section, we review the precise definitions and examples of skew braces.

\begin{definition}\cite{GuarnieriVendramin2017}
A \emph{(left) skew brace} is a triple $\skb$ such that $(X,+)$ and $(X,\circ)$ are groups and
\begin{equation}\label{eq:brace-relation}
  a\circ (b+c)=a\circ b + (-a)+a\circ c
\end{equation}
for all $a,b,c\in X$. Here the symbol $-a$ denotes the inverse of $a$ with respect to $(X,+)$. If $(X,+)$ is abelian, then $\skb$ is called a \emph{brace}. \cref{eq:brace-relation} is called the brace relation.
\end{definition}

Throughout the paper, given a skew brace $\skb$, we refer to $(X,+)$ as the additive group\footnote{Note that $(X,\add)$ is not necessarily abelian in a skew brace.} and to $(X,\circ)$ as the multiplicative group of $\skb$. The symbol $-a$ denotes the inverse of $a$ with respect to the additive group, while $\invcirc{a}$ denotes the inverse of $a$ with respect to the multiplicative group $(X,\circ)$.

It is known that the additive group and multiplicative share the same identity element, which we denote by $0$.  A standard map associated with a left skew brace is
$\lambda_a(b)=-a+a\circ b$.
The brace relation is equivalent to the fact that each $\lambda_a$ is an automorphism of $(X,+)$ and the map $a\mapsto\lambda_a$ is a group homomorphism from $(X,\circ)$ to $\Aut(X,+)$.

 \begin{proposition}[\cite{zbMATH07242365}]\label{prop:lambda}
Let $(A,+)$ be a group.
Then the assignments
\[
  \lambda(a)(b) = -a + a \circ b,
  \qquad
  a \circ b = a + \lambda(a)(b)
\]
are mutually inverse, and give a bijective correspondence between
\begin{enumerate}
\item the operations $\circ$ on $A$ such that $(A,\add,\mul)$ is a skew brace,
  and
\item the maps $\lambda \colon A \to \operatorname{Aut}(A,+)$ satisfying
\begin{equation}\label{eq:GFE}
  \lambda\bigl(a + \lambda(a)(b)\bigr) = \lambda(a)\lambda(b)
  \qquad (a, b \in A).
\end{equation}
\end{enumerate}
\end{proposition}

The maps satisfying \eqref{eq:GFE} are called \emph{gamma functions} in
\cite{zbMATH07242365}, where the correspondence is stated for right skew braces
in multiplicative notation; the equivalence with regular subgroups of the
holomorph $\operatorname{Hol}(A) = A \rtimes \operatorname{Aut}(A)$ goes back
to \cite{GuarnieriVendramin2017}.

\begin{definition}
    A (left) skew brace $\skb$ that satisfies
      \[(b\add c)\mul a =(b\mul a)- a \add (c\mul a)\]
    for any $a,b,c \in X$ is called a \emph{two-sided skew brace}. 
\end{definition}

\subsection{Examples of skew braces}
In this section, we present several examples of skew braces.

\begin{example}
Let $(X,\mul)$ be a group and $a,b \in X$. 
    \begin{enumerate}
        \item trivial skew brace
        
         If we define $(X,\add)$ by $a + b \coloneqq a \mul b$, then $\skb$ becomes a skew brace called a trivial skew brace. 
        \item almost trivial skew brace

         If we define $(X,\add)$ by $a + b \coloneqq b \mul a$, then $\skb$ becomes a skew brace called an almost trivial skew brace.
    \end{enumerate}
    From the above examples, we can see that skew braces are a generalization of the notion of groups. 
\end{example}
We denote SmallSkewbrace$(n,m)$ in \cite{YangBaxter} as skb$(n,m)$.
\begin{example}\label{ex:skb(4,2)}     
         skb(4,2)\cite{YangBaxter}: Let $X = \left\{0,1,2,3 \right\}$, and define the operations as follows: 
\begin{table}[h]
\parbox{0.45\linewidth}{  
        \centering
        \begin{tabular}{|c||c|c|c|c|}
                \hline 
                $\mul$ & 0 &1 &2 &3 \\
                \hline \hline
                0 & 0 &1 &2 &3 \\
                \hline
                1 & 1 &0 &3 &2 \\
                \hline
                2 & 2 &3 &0 &1 \\
                \hline
                3 & 3 &2 &1 &0 \\ 
               \hline
            \end{tabular}
            \caption{Operation table for $\mul$ ($\cong C_2\times C_2$)}
            \label{tab:skb(4,2)_mul}
        }
\parbox{0.45\linewidth}{          
            \centering
            \begin{tabular}{|c||c|c|c|c|}
                \hline
                $\add$ & 0 & 1 &  2& 3\\
               \hline \hline
                0&  0&  1&  2&3 \\
               \hline
                1&  1&  2&  3&0 \\
                \hline
                2&  2&  3&  0&1 \\
               \hline
                3&  3&  0&  1&2 \\
               \hline
            \end{tabular}
            \caption{Operation table for $\add$ ($\cong C_4$)}
            \label{tab:skb(4,2)_add}
            }    
\end{table} 
 
In this case, $\skb$ is a skew brace (in particular, a brace). Note that $(X,\mul)$ is isomorphic to $C_2 \times C_2$, and $(X,\add)$ is isomorphic to $C_4$.  
\end{example}

\begin{example}\label{ex:skb(8,5)}
skb(8,5): Let $X = \left\{0,1,2,3,4,5,6,7 \right\}$, and define the operations as follows:
    \begin{table}[h]
        \parbox{0.45\linewidth}{  
        \centering
        \begin{tabular}{|c||c|c|c|c|c|c|c|c|}
                \hline 
                $\mul$ & 0 &1 &2 &3 &4 &5 &6 &7\\
                \hline \hline
                0 & 0 &1 &2 &3 &4 &5 &6 &7\\
                \hline
                1 & 1& 4 &7 &2 &5 &0 &3 &6 \\
                \hline
                2 & 2 &7 &4 &1 &6 &3 &0 &5\\
                \hline
                3 & 3 &2 &1 &0 &7 &6 &5 &4\\ 
                \hline
                4 & 4 & 5 & 6 & 7 & 0& 1 &2 &3\\
                \hline
                5 & 5 & 0 & 3 & 6 &1 &4 &7 &2 \\
                \hline
                6 & 6 & 3 & 0 & 5 &2 & 7 & 4 &1 \\
                \hline
                7 & 7 & 6 & 5 & 4 & 3 & 2 & 1 &0 \\
                \hline
            \end{tabular}
            \caption{Operation table for $\mul$ ($\cong C_4\times C_2$)}
            \label{tab:skb(8,5)_mul}
        }
        \parbox{0.45\linewidth}{          
            \centering
            \begin{tabular}{|c||c|c|c|c|c|c|c|c|}
                \hline
                $\add$ & 0 & 1 &  2& 3 &4 &5 &6 &7\\
               \hline \hline
                0&  0&  1&  2&3 &4 &5 &6 &7\\
               \hline
                1&  1&  2&  3&4 &5 &6 &7 &0 \\
                \hline
                2&  2&  3&  4&5 &6 &7 &0 &1 \\
               \hline
                3&  3&  4&  5&6 &7 &0 &1 &2 \\
               \hline
                4&  4&  5&  6&  7& 0 &1  &2  &3\\
               \hline
                5& 5& 6& 7&  0& 1& 2& 3& 4\\
               \hline
                6& 6& 7& 0& 1& 2& 3& 4& 5\\
               \hline
                7& 7& 0& 1& 2& 3& 4& 5& 6\\
               \hline
            \end{tabular}
            \caption{Operation table for $\add$ ($\cong C_8$)}
            \label{tab:skb(8,5)_add}
        }
\end{table} 

In this case, $\skb$ is a skew brace (in particular, a brace). Note that $(X,\mul)$ is isomorphic to $C_4 \times C_2$, and $(X,\add)$ is isomorphic to $C_8$. 
\end{example}

\begin{example}\label{ex:skb(8,45)}      
          skb(8,45): Let $X = \left\{0,1,2,3,4,5,6,7 \right\}$, and define the operations as follows:
        \begin{table}[h]
            \parbox{0.45\linewidth}{  
        \centering
        \begin{tabular}{|c||c|c|c|c|c|c|c|c|}
                \hline 
                $\mul$ & 0 &1 &2 &3 &4 &5 &6 &7\\
                \hline \hline
                0 & 0 &1 &2 &3 &4 &5 &6 &7\\
                \hline
                1 & 1& 7& 0& 6& 5& 3& 4& 2\\
                \hline
                2 & 2& 0& 7& 5& 6& 4& 3&1\\
                \hline
                3 & 3& 6& 5& 0& 7& 2& 1&4\\ 
                \hline
                4 & 4& 5& 6&  7& 0&  1& 2&3\\
                \hline
                5 & 5& 3& 4& 2& 1& 7& 0&6 \\
                \hline
                6 & 6& 4& 3& 1& 2&  0&  7&5 \\
                \hline
                7 & 7& 2&1 &4 & 3& 6 &5 &0 \\
                \hline
            \end{tabular}
            \caption{Operation table for $\mul$ ($\cong C_4 \times C_2$)}
            \label{tab:skb(8,45)_mul}
        }
        \parbox{0.45\linewidth}{          
            \centering
            \begin{tabular}{|c||c|c|c|c|c|c|c|c|}
                \hline
                $\add$ & 0 & 1 &  2& 3 &4 &5 &6 &7\\
               \hline \hline
                0&  0&  1&  2&3 &4 &5 &6 &7\\
               \hline
                1&  1&  0&  3& 2& 5& 4& 7&6 \\
                \hline
                2&  2&  3&  0& 1& 6& 7& 4&5 \\
               \hline
                3&  3&  2&  1& 0& 7& 6& 5& 4\\
               \hline
                4&  4&  5&  6&  7& 0&  1&  2& 3\\
               \hline
                5& 5& 4& 7&  6& 1& 0& 3&2 \\
               \hline
                6& 6& 7& 4& 5& 2& 3& 0&1 \\
               \hline
                7& 7& 6& 5& 4& 3& 2& 1& 0\\
               \hline
            \end{tabular}
            \caption{Operation table for $\add$ ($\cong C_2 \times C_2 \times C_2$)}
            \label{tab:skb(8,45)_add}
        }
\end{table} 

In this case, $\skb$ is a skew brace (in particular, a brace). Note that $(X,\mul)$ is isomorphic to $C_4 \times C_2$, and $(X,\add)$ is isomorphic to $C_2 \times C_2 \times C_2$. 
\end{example}

\subsection{Set-theoretic Yang--Baxter solutions and $z$-deformations}

\begin{definition}\cite{Drinfeld1992}
Let $X$ be a non-empty set.  A map $r:X\times X\to X\times X$ is a \emph{set-theoretic solution of the Yang--Baxter equation} if
\begin{equation*}\label{eq:YBE}
  (r\times\id)(\id\times r)(r\times\id)=(\id\times r)(r\times\id)(\id\times r)
\end{equation*}
as maps $X^3\to X^3$.

We write a solution $r$ as
\[
  r(a,b)=(\sigma_a(b),\tau_b(a)).
\]
Then the solution is 
\begin{itemize}
    \item \emph{left non-degenerate}, respectively \emph{right non-degenerate}, if every $\sigma_a$, respectively every $\tau_a$, is bijective for every $a\in X$.
    \item \emph{non-degenerate} if it is both left and right non-degenerate.
    \item \emph{involutive} if $r^2=\mathrm{id}$.
\end{itemize}
\end{definition}

The next definition gives a standard solution of the Yang--Baxter equation coming from a skew brace.

\begin{definition}[associated solution]
    The associated solution of a skew brace is given by
\begin{equation}\label{eq:associated-solution}
  \sigma_a(b)=\lambda_a(b)=-a+a\circ b,
  \qquad
  \tau_b(a)=\invcirc{(-a+a\circ b)}\circ a\circ b.
\end{equation}
For a brace, this solution is involutive.  The following deformation supplies non-involutive solutions in many cases.
\end{definition}

Doikou and Rybo{\l}owicz introduced new solutions, called $z$-defomations, generalizing the associated solution (\cref{eq:associated-solution}).

\begin{definition}\cite{DoikouRybolowicz2024Novel}
Let $\skb$ be a skew brace.  An element $z\in X$ is called \emph{$u$-distributive} if
\begin{equation}\label{eq:u-dist}
  (a-b+c)\circ z=a\circ z-b\circ z+c\circ z
\end{equation}
for all $a,b,c\in X$.
\end{definition}

Note that the identity element is always $u$-distributive. Also, if $X$ is a two-sided skew brace, then every element is $u$-distributive. This includes the case of braces coming from radical rings.

\begin{definition}[$z$-deformation]
Let $\skb$ be a skew brace and let $z\in X$ be $u$-distributive (\cref{eq:u-dist}).  The \emph{$z$-deformation} associated with $z$ is the map
\begin{equation*}\label{eq:z-deformation}
  r_z(a,b)=\bigl(\sigma_a^z(b),\tau_b^z(a)\bigr),
\end{equation*}
where
\begin{equation}\label{eq:z-deformation-components}
  \sigma_a^z(b)=a\circ b-a\circ z+z,
  \qquad
  \tau_b^z(a)=\invcirc{\sigma_a^z(b)}\circ a\circ b.
\end{equation}
Then $(X,r_z)$ is a non-degenerate set-theoretic solution of the Yang--Baxter equation \cite{DoikouRybolowicz2024Novel}.
\end{definition}

The $z$-deformation associated with the identity element $z=0$ is the associated solution.

\subsection{Quandles 
}

\begin{definition}
A \emph{quandle} is a pair $(X,*)$ consisting of a set $X$ and a binary operation $*:X\times X\to X$ satisfying:
\begin{enumerate}[label=(Q\arabic*)]
  \item $x*x=x$ for all $x\in X$;
  \item for each $y\in X$, the right translation $S_y:X\to X$, $S_y(x)=x*y$, is bijective;
  \item $(x*y)*z=(x*z)*(y*z)$ for all $x,y,z\in X$.
\end{enumerate}

\end{definition}

\begin{example}\cite{Akita2023, Andruskiewitsch2002FromRT}
Let $G$ be a group and let $\varphi\in\Aut(G)$.  In multiplicative notation,
\[
  x*y=y+\varphi(xy^{-1})
\]
defines a \emph{twisted conjugation quandle} (\emph{twisted homogeneous crossed set}).  In additive notation for the group operation, this becomes
\begin{equation}\label{eq:twisted-conj-additive}
  x*y=\varphi(-y+x)+y.
\end{equation}
If $G$ is abelian, this is an Alexander quandle:
\begin{equation}\label{eq:Alexander-general}
  x*y=\varphi(x)+(\id-\varphi)(y).
\end{equation}
\end{example}

\begin{example}\cite{Nelson2003TopologyPC}
Let $n\geq 1$ and $m\in(\mathbb{Z}/n\mathbb{Z})^\times$.  The \emph{cyclic linear quandle}
\[
  Q(n,m)=\Z_n[t^{\pm1}]/(t-m)
\]
has underlying set $C_n$ and operation
\begin{equation}\label{eq:linear-quandle}
  x*y=mx+(1-m)y.
\end{equation}
\end{example}

\section{Construct quandles from skew braces}\label{sec:construct_qdl}
In this section, we prove Theorem A and B.

\begin{definition}[derived solution\cite{zbMATH01585085}]
   Let $(X,r)$ be a left non-degenerate Yang--Baxter solution, written as
\[
  r(a,b)=(\sigma_a(b),\tau_b(a)).
\]
The \emph{derived solution} is the map
\begin{equation}\label{eq:derived-solution}
  r'(a,b)=\bigl(b,\sigma_b(\tau_{\sigma_a^{-1}(b)}(a))\bigr).
\end{equation}
Then $(X,r')$ is a non-degenerate set theoretic solution of the Yang--Baxter equation. 
  
\end{definition}

For $z$-deformations of a skew brace, Doikou, Rybo{\l}owicz and Stefanelli
showed that the derived solution defines a quandle operation on $X$.

\begin{proposition}\cite{DoikouRybolowiczStefanelli2024}\label{prop:derived-operation}
Let $\skb$ be a skew brace and let $z\in X$ be $u$-distributive.  Let $r_z$ be the $z$-deformation.  The operation defined by the second component of the derived solution of $r_z$ is given explicitly by
\begin{equation}\label{eq:derived-operation}
  a*b:=\sigma_b(\tau_{\sigma_a^{-1}(b)}(a))=b-z+a\circ z-b\circ z+z
\end{equation}
and this operation $*$ satisfies the quandle axioms. This is the quandle associated with the derived solution of $r_z$.
\end{proposition}

\begin{theorem}[Theorem A, Derived quandles of $z$-deformations]\label{thm:twisted-conj}
Let $\skb$ be a skew brace and let $z\in X$ be $u$-distributive.  The quandle $(X,*)$ defined by \cref{eq:derived-operation} is a twisted conjugation quandle over the additive group $(X,+)$.  Moreover, if $\skb$ is a brace, then $(X,*)$ is an Alexander quandle. More precisely, the map 
\begin{equation}\label{eq:phi-z}
  \varphi_z:X\to X,\qquad \varphi_z(a)=-z+a\circ z,
\end{equation}
 is an automorphism of the group $(X,+)$ and
\begin{equation*}\label{eq:derived-as-twisted}
  a*b=b+\varphi_z(a-b).
\end{equation*}
If $(X,+)$ is abelian, then $(X,*)$ is an Alexander quandle:
\begin{equation}\label{eq:derived-as-Alexander}
  a*b=\varphi_z(a)+b-\varphi_z(b).
\end{equation}
\end{theorem}

\begin{proof}
First we prove that $\varphi_z$ is bijective.  Define a map $\psi :X\to X$ by
\[
  \psi_z(a)=(z+a)\circ \invcirc{z}.
\]
for all $u$-distributive $z \in X$.
Then
\[
  \psi_z(\varphi_z(a))=(z+(-z+a\circ z))\circ \invcirc{z}=a
\]
and
\[
  \varphi_z(\psi_z(a))=-z+((z+a)\circ\invcirc{z})\circ z=a.
\]
Thus $\psi_z=\varphi_z^{-1}$.

Next, using $u$-distributivity, for all $a,b\in X$ we obtain
\begin{align*}
  \varphi_z(a+b)
  &=-z+(a+b)\circ z \\
  &=-z+(a-0+b)\circ z \\
  &=-z+a\circ z+-z+b\circ z \\
  &=\varphi_z(a)+\varphi_z(b).
\end{align*}
Hence $\varphi_z\in\Aut(X,+)$.

Finally,

\begin{align*}
  a*b&=b-z+a\circ z-b\circ z+z \\
     &=b-z +(a-b+0)\mul z  \\
     &=b+\varphi_z(a-b),
\end{align*}
again by $u$-distributivity.  This is precisely the twisted conjugation form \cref{eq:twisted-conj-additive}.  If $(X,+)$ is abelian, then
\[
  b+\varphi_z(a-b)=b+\varphi_z(a)-\varphi_z(b)=\varphi_z(a)+b-\varphi_z(b),
\]
which is the Alexander form \cref{eq:Alexander-general}.
\end{proof}

\begin{theorem}[Theorem B, Cyclic additive case]\label{thm:cyclic-Alexander}
Let $\skb$ be a brace whose additive group is identified with $\mathbb{Z}/n\mathbb{Z}$.  Let $z\in X$ be $u$-distributive, and let $(X,*)$ be the quandle obtained from the derived solution of the $z$-deformation.  Put
\[
  m_z=-z+1\circ z,
\]
where $1$ denotes the standard generator of $\mathbb{Z}/n\mathbb{Z}$, equivalently the multiplicative identity of the ring $\mathbb{Z}/n\mathbb{Z}$.  Then $m_z\in(\mathbb{Z}/n\mathbb{Z})^\times$ and
\[
  (X,*)\cong Q(n,m_z)=\Lambda_n/(t-m_z),
\]
where $\Lambda_n=\Z_n[t^{\pm1}]$.
Equivalently, under the additive identification $X=C_n$, the operation is
\[
  a*b=m_z a+(1-m_z)b.
\]
\end{theorem}

\begin{proof}
Define a map $\varphi_z:X\to X$ by
\[
\varphi_z(a)\coloneqq-z+a\mul z,
\]
and define a map $f:\Lambda_n\to C_n$ by
\[
f(t)\coloneqq \varphi_z(1) = m_z.
\]
Then $f$ is a surjective ring homomorphism.
Moreover, since
\[
\ker f=(t-\varphi_z(1)),
\]
the First Isomorphism Theorem for rings induces a ring isomorphism
\[
\bar{f}:\Lambda_n/(t-\varphi_z(1))\longrightarrow C_n.
\]

Furthermore, $f$ is a quandle homomorphism. Let
$g(t),h(t)\in\Lambda_n$. Then
\begin{align*}
f(g(t)*h(t))
&=f\bigl(tg(t)\add(1-t)h(t)\bigr)\\
&=\varphi_z(1)g(\varphi_z(1))
   \add(1-\varphi_z(1))h(\varphi_z(1))\\
&=\varphi_z(g(\varphi_z(1)))
   +(\id-\varphi_z)(h(\varphi_z(1)))\\
&=g(\varphi_z(1))*h(\varphi_z(1))\\
&=f(g(t))*f(h(t)).
\end{align*}
Hence the induced map $\bar{f}$ is also a quandle homomorphism.
Since $\bar{f}$ is bijective as a map of sets, it follows that
\[
\Lambda_n/(t-\varphi_z(1))
\cong
(C_n,*)
\]
as quandles.

Also, the quandle operation in \cref{prop:derived-operation} is now given by
\begin{align*}
    a*b &= \varphi_z(a) + b - \varphi_z(b)\\
    &= m_za+(1-m_z)b.
\end{align*}
\end{proof}

Here we record sample computations from small skew braces.  We use the notation $\operatorname{skb}(n,i)$ for the $i$-th skew brace of order $n$ in a fixed small-skew-brace list, as in the computations.

\begin{example}\label{ex:derived-small}
For the following small braces, the derived quandles of $z$-deformations are as follows.

\begin{center}
\renewcommand{\arraystretch}{1.2}
\begin{tabular}{>{\raggedright\arraybackslash}p{0.22\linewidth} >{\raggedright\arraybackslash}p{0.23\linewidth} >{\raggedright\arraybackslash}p{0.45\linewidth}}
\toprule
Skew brace & Group types & Derived quandles \\
\midrule
$\operatorname{skb}(4,2)$ & $(X,+)\cong C_4$, $(X,\circ)\cong C_2\times C_2$ &
$z=0,2$: trivial quandle; $z=1,3$: $\Lambda_4/(t-3)$ \\
\addlinespace
$\operatorname{skb}(8,5)$ & $(X,+)\cong C_8$, $(X,\circ)\cong C_4\times C_2$ &
$z=0,4$: trivial quandle; $z=2,6$: $\Lambda_8/(t-5)$; $z=1,3,5,7$: $\Lambda_8/(t-3)$ \\
\addlinespace
$\operatorname{skb}(8,45)$ & $(X,+)\cong C_2^3$, $(X,\circ)\cong C_4\times C_2$ &
$z=0,4$: trivial quandle; $z=1,2,5,6$: $\Lambda_2/(t^3+t^2+t+1)$; $z=3,7$: $\Lambda_2/(t^2+1)\oplus\Lambda_2/(t+1)$ \\
\bottomrule
\end{tabular}
\end{center}
\end{example}

\section{Extension to General Left Braces via \texorpdfstring{$\ell$}{l}-Representations }
\label{sec:general_left_braces}

In this section we prove Theorem C. 
We now study the inverse problem suggested by \cref{thm:cyclic-Alexander}: which cyclic linear quandles actually occur from $z$-deformations of skew braces with fixed additive group $C_n$.

The standard radical ring-type construction yields two-sided braces, which necessarily have commutative multiplicative groups. However, when considering general left braces whose additive group is $C_n \cong \mathbb{Z}/n\mathbb{Z}$, the multiplicative group $(C_n, \mul)$ may be non-abelian. Extending the realization problem to general left braces constitutes a central direction of our investigation.Throughout this section we identify the additive group $C_n$ with the additive group of the ring $\mathbb{Z}/n\mathbb{Z}$, so that $\mathrm{Aut}(C_n) = (\mathbb{Z}/n\mathbb{Z})^\times$ acts by multiplication.

\subsection{Realization of cyclic linear quandles}

We summarize the classification problem for general left braces realizing $\Qnm$ as follows.

\begin{theorem}[Theorem C, Classification Problem as an $\ell$-Equation]
\label{quest:l_classification}

Let $m\in (\mathbb{Z}/n\mathbb{Z})^\times$.  The cyclic linear quandle $Q(n,m)$ is exactly realized by a $z$-deformation of a  brace with additive group $C_n$ if and only if 
 there exist $z \in C_n$ and the map
 \[
 \ell \colon C_n \longrightarrow (\mathbb{Z}/n\mathbb{Z})^\times
 \]
 satisfying the system of equations
 \begin{align}\label{eq:sys_l_1}
 \ell(a \add \ell(a)b) &= \ell(a)\ell(b) ,  \\
 \label{eq:sys_l_2}
 (\ell(a) - 1)z &= (m - 1)a  
 \end{align}
 for all $a, b \in C_n$. 
 \end{theorem}

 \begin{proof}
 We first prove necessity. 
 Suppose that $Q(n,m)$ is exactly realized by a skew brace $(C_n,\add,\mul)$ and a $u$-distributive element $z\in C_n$.  

 Since the additive group is cyclic, each map $\lambda_a$ is multiplication by a unit $\ell(a)\in(\mathbb{Z}/n\mathbb{Z})^\times$:
 \[
   \lambda_a(b)=-a+a \mul b  = \ell(a)b,
 \]
 and define $\ell\colon C_n \longrightarrow (\mathbb{Z}/n\mathbb{Z})^\times$ in this way.
 Then
 \begin{equation}\label{eq:ell-equation}
   a\mul b=a+\ell(a)b.
 \end{equation}
 Since $\lambda_{a\circ b}=\lambda_a\circ\lambda_b$, we have
 \[
 \ell(a \add \ell(a)b) = \ell(a)\ell(b),
 \]
 and thus \cref{eq:sys_l_1} holds. Also, by the proof of \cref{thm:cyclic-Alexander}, we have

 \begin{align*}\label{eq:ell-z-condition}
 &&\varphi_z(a)=-z+a\mul z &= ma.\\
 \intertext{for every $a\in C_n$. Therefore} 
    &&\varphi_z(a) &= ma.\\
    &\Longleftrightarrow&
   \ell(a)z-z +a &= ma \\
   &\Longleftrightarrow& (\ell(a)-1)z &=(m-1)a,
 \end{align*}
 which is \cref{eq:sys_l_2}.

Conversely, suppose $z$ and $\ell$ satisfy \eqref{eq:sys_l_1} and \eqref{eq:sys_l_2}.
Since $\operatorname{Aut}(C_n) = (\mathbb{Z}/n\mathbb{Z})^{\times}$, the map
$\ell$ defines $\lambda \colon C_n \to \operatorname{Aut}(C_n)$ by
$\lambda(a)(b) = \ell(a)b$, and \eqref{eq:sys_l_1} is exactly \eqref{eq:GFE}.
By Proposition~\ref{prop:lambda}, the operation
$a \circ b = a + \ell(a)b$ makes $(C_n, \add, \mul)$ into a skew brace; since
$C_n$ is abelian it is in fact a brace.

By using \cref{eq:sys_l_2}, it is shown that $z$ is u-distributive.
\begin{align*}
    (a-b+c) \circ z &= (a-b+c)+\ell(a-b+c)z \\
    &=(a-b+c)+(m-1)(a-b+c)+z\\
    &=a+(m-1)a+z-b-(m-1)b-z+c+(m-1)c+z\\
    &=a+\ell(a)z-b-\ell(b)z+c+\ell(c)z\\
    &=a \circ z -b \circ z +c \circ z 
\end{align*}

Then, using \cref{prop:derived-operation}, we can construct a quandle from this skew brace. This quandle is given as follows:
The exact realization condition gives
\[
  a\circ z-z=ma.
\]

By \cref{eq:sys_l_2}, the condition $(\ell(a)-1)z = (m-1)a$ for all $a \in C_n$ is equivalent to 
\[
\varphi_z(a) =- z+ a \mul z  = ma.
\]
Consequently, the quandle operation $*_z$ on $C_n$ constructed via \cref{prop:derived-operation} is given by
\[
a *_z b = \varphi_z(a) + b - \varphi_z(b) = ma + (1-m)b,
\]
which yields the Alexander quandle $\Qnm = \Lambda_n / (t - m)$.
\end{proof}

\begin{example}[Affinely Linear Case: $\ell(a) = 1 + ca$]
\label{ex:affine_l}
Consider the simple case where the map $\ell \colon C_n \to (\mathbb{Z}/n\mathbb{Z})^\times$ is given by an affine linear form 
\begin{equation}\label{eq:standard_cons}
  \ell(a) = 1 + ca 
\end{equation}
for some constant $c \in \mathbb{Z}/n\mathbb{Z}$. 

\begin{enumerate}
    \item[(1)] \textbf{Condition for \cref{eq:sys_l_1}:} 
    Substituting $\ell(a) = 1 + ca$ into \cref{eq:sys_l_1}, the left-hand side yields
    \[
      \ell(a + \ell(a)b) = 1 + c(a + (1 + ca)b) = 1 + ca + cb + c^2 ab,
    \]
    while the right-hand side yields
    \[
      \ell(a)\ell(b) = (1 + ca)(1 + cb) = 1 + ca + cb + c^2 ab.
    \]
    Since both sides coincide identically for all $a, b \in C_n$, the map $\ell(a) = 1 + ca$ always satisfies \cref{eq:sys_l_1} for any $c \in \mathbb{Z}/n\mathbb{Z}$, 
    provided that $\operatorname{Im}(\ell) \subseteq (\mathbf{Z}/n\mathbf{Z})^{\times}$.
    For a positive integer $n$, let $\operatorname{rad}(n)$ denote the radical of
    $n$, that is, the product of the distinct primes dividing $n$.
    Then $\operatorname{Im}(\ell) \subseteq (\mathbf{Z}/n\mathbf{Z})^{\times}$ holds
    if and only if $\operatorname{rad}(n) \mid c$ : if some prime $p \mid n$ does not
    divide $c$, then $ca$ runs over all residues modulo $p$ as $a$ varies, so
    $1 + ca \equiv 0 \pmod p$ for some $a$; conversely, if every prime divisor of
    $n$ divides $c$, then $1 + ca$ is coprime to $n$ for every $a$.

    \item[(2)] \textbf{Condition for \cref{eq:sys_l_2}:} 
    Equation \cref{eq:sys_l_2} reduces to
    \[
      (\ell(a) - 1)z = (1 + ca - 1)z = caz = (m - 1)a 
    \]
    for all $a \in C_n$. This holds if and only if 
    \[
      cz = m - 1 .
    \]
\end{enumerate}

As we said in the Introduction, we call the construction associated with $\ell$ of the form \cref{eq:standard_cons} the standard construction.
\end{example}

\subsection{Freedom arising from non-generators \texorpdfstring{$z$}{z}}

The degree of freedom in choosing $\ell$ strongly depends on whether $z$ is an additive generator of $C_n$.

If $z$ is an additive generator of $C_n$, then $z$ is invertible modulo $n$. In this case, \cref{eq:sys_l_2} uniquely determines $\ell(a)$ as
\[
\ell(a) = 1 \add (m - 1)z^{-1}a .
\]
Hence, changing $z$ to another additive generator essentially yields a structure isomorphic to the standard case where $z = 1$.

On the other hand, if $z$ is a non-generator (i.e., $\gcd(z,n) > 1$), the stabilizer subgroup of $z$ under multiplicative action,
\[
K_z = \set{u \in (\mathbb{Z}/n\mathbb{Z})^\times \mid (u - 1)z \equiv 0 \pmod{n}},
\]
becomes non-trivial. Given a particular solution $\ell_0(a) = 1 \add ca$, a general solution can be perturbed in the direction of $K_z$, taking the form
\[
\ell(a) = (1 \add ca)\kappa(a) 
\]
for some map $\kappa \colon C_n \to K_z$. Although not every choice of $\kappa$ satisfies the cocycle condition \cref{eq:sys_l_1}, the non-triviality of $K_z$ provides the structural freedom necessary for non-isomorphic multiplicative groups—including non-abelian ones—to arise when $z \neq 1$.

\section{The multiplicative group of the standard construction}\label{sec:the_multiplicative_group_of_the_standard_construction}

The braces produced by the standard construction are abelian cyclic braces
in the sense of Rump \cite{Rump2007cyclic}, and their multiplicative groups
are therefore known.
We record this for later reference.

Let $c = m - 1$ and let $(C_n,\add,\mul)$ be the brace given by the standard
construction, so that
\[
  a \circ b = a + \ell(a)b = a + b + cab .
\]
Its socle is $\operatorname{Soc}(C_n) = \{a \in C_n : ca \equiv 0 \pmod n\}$,
of order $\gcd(c,n)$; this is the socle order $d$ of \cite{Rump2007cyclic}.

\begin{proposition}[\cite{Rump2007cyclic}]\label{prop:multgroup}
Let $m \in (\mathbb{Z}/n\mathbb{Z})^{\times}$ satisfy
$\operatorname{rad}(n) \mid (m-1)$, and let $(C_n,\add, \mul)$ be the brace
given by the standard construction. Then
\[
  (C_n, \circ) \cong
  \begin{cases}
    C_{n/2} \times C_2, & \text{if } 4 \mid n \text{ and } m \equiv 3 \pmod 4,\\
    C_n, & \text{otherwise.}
  \end{cases}
\]
\end{proposition}

\begin{proof}

Write $c = m-1$ and $d = \gcd(c,n)$, the socle order.
Since $\operatorname{rad}(n) \mid c$ we have $v_2(c) \geq 1$, and since
$4 \mid n$ we have $v_2(n) \geq 2$; hence
$v_2(d) = \min(v_2(c), v_2(n))$ satisfies $v_2(d) = 1$ if and only if
$v_2(c) = 1$.
Equivalently, $4 \mid d$ if and only if $4 \mid c$, that is, if and only if
$m \not\equiv 3 \pmod 4$.
By \cite[Proposition 6]{Rump2007cyclic} the multiplicative group is cyclic
precisely in that case.
In the remaining case $v_2(c) = 1$, the odd part is cyclic by
\cite[Propositions 3 and 6]{Rump2007cyclic}, while
\cite[Proposition 4]{Rump2007cyclic} gives
$C_{2^{\alpha-1}} \times C_2$ for the $2$-primary part, where
$\alpha = v_2(n)$. Combining these yields $C_{n/2} \times C_2$.
\end{proof}

\subsection{Examples}

In this subsection, we discuss some examples.

\begin{example}
Let $n=4$ and $m=3$.
Then $c=2$,
so
\[
4\mid n,
\qquad
m\equiv3\pmod4.
\]
Hence
\[
(C_4, \circ)
\cong
C_2\times C_2.
\]
This agrees with the standard brace associated with
$\Lambda_4/(t-3)$.
\end{example}

\begin{example}
Let $n=8$ and $m=5$. Then $c=4$ and
$v_2(c)=2$. Hence
\[
(C_8, \circ)
\cong
C_8.
\]
Notice that the same linear quandle
$\Lambda_8/(t-5)$
may arise from different brace constructions.
However, for the standard construction ($z=1$), the multiplicative
group is cyclic.
\end{example}

\begin{example}
Let $n=12$ and $m=7$. 
Then \[c=6,
\qquad
\radn(12)=6\mid c.
\]
Moreover,
\[
4\mid12,
\qquad
m\equiv3\pmod4.
\]
Hence
\[
(C_{12},\circ)
\cong
C_6\times C_2.
\]
\end{example}

\section*{Acknowledgment}

I would like to thank my supervisor, Professor Koya Shimokawa, for his
guidance, and Professors Kokoro Tanaka, Kanako Ohshiro, and Cindy (Sin Yi) Tsang  for their
helpful comments on this work.

\section*{Declaration on the use of AI tools}

The author used Claude (Anthropic) for language editing and for proofreading the manuscript and  checking
for inconsistencies in notation and references. All mathematical content was developed and verified by the
author, who takes full responsibility for the final text.



\bibliographystyle{amsplain}
\bibliography{references}

@incollection{Drinfeld1992,
  author    = {Drinfeld, V. G.},
  title     = {On some unsolved problems in quantum group theory},
  booktitle = {Quantum Groups},
  series    = {Lecture Notes in Mathematics},
  volume    = {1510},
  publisher = {Springer},
  address   = {Berlin},
  pages     = {1--8},
  year      = {1992}
}

@article{DoikouRybolowicz2024Novel,
  author  = {Doikou, Anastasia and Rybo{\l}owicz, Bernard},
  title   = {Novel non-involutive solutions of the {Yang--Baxter} equation from (skew) braces},
  journal = {Journal of the London Mathematical Society},
  volume  = {110},
  number  = {4},
  pages   = {e12999},
  year    = {2024}
}

@article{DoikouRybolowiczStefanelli2024,
  author  = {Doikou, Anastasia and Rybo{\l}owicz, Bernard and Stefanelli, Paola},
  title   = {Quandles as pre-{Lie} skew braces, set-theoretic {Hopf} algebras and universal {$R$}-matrices},
  journal = {Journal of Physics A: Mathematical and Theoretical},
  volume  = {57},
  number  = {40},
  pages   = {405203},
  year    = {2024}
}

@article{GuarnieriVendramin2017,
  author  = {Guarnieri, L. and Vendramin, L.},
  title   = {Skew braces and the {Yang--Baxter} equation},
  journal = {Mathematics of Computation},
  volume  = {86},
  number  = {307},
  pages   = {2519--2534},
  year    = {2017}
}

@article{Joyce1982,
  author  = {Joyce, David},
  title   = {A classifying invariant of knots, the knot quandle},
  journal = {Journal of Pure and Applied Algebra},
  volume  = {23},
  pages   = {37--65},
  year    = {1982}
}

@article{Matveev1984,
  author  = {Matveev, S. V.},
  title   = {Distributive groupoids in knot theory},
  journal = {Mathematics of the USSR-Sbornik},
  volume  = {47},
  pages   = {73--83},
  year    = {1984}
}

@article{Rump2007,
  author  = {Rump, Wolfgang},
  title   = {Braces, radical rings, and the quantum {Yang--Baxter} equation},
  journal = {Journal of Algebra},
  volume  = {307},
  number  = {1},
  pages   = {153--170},
  year    = {2007}
}

@article{Rump2007cyclic,
 author = {Rump, Wolfgang},
 title = {Classification of cyclic braces.},
 fjournal = {Journal of Pure and Applied Algebra},
 journal = {J. Pure Appl. Algebra},
 issn = {0022-4049},
 volume = {209},
 number = {3},
 pages = {671--685},
 year = {2007},
 language = {English},
 doi = {10.1016/j.jpaa.2006.07.001},
 zbMATH = {5137671},
 Zbl = {1170.16031}
}

@article{Akita2023,
 author = {Akita, Toshiyuki},
 title = {Embedding {A}lexander quandles into groups},
 journal = {Journal of Knot Theory and Its Ramifications},
 volume = {32},
 number = {02},
 pages = {2350011},
 year = {2023},
 doi = {10.1142/S0218216523500116},
 URL = {https://doi.org/10.1142/S0218216523500116},
 eprint = {https://doi.org/10.1142/S0218216523500116}
}

@article{Andruskiewitsch2002FromRT,
  title={From racks to pointed {H}opf algebras},
  author={Nicol{\'a}s Andruskiewitsch and Mat{\'i}as Gra{\~n}a},
  journal={Advances in Mathematics},
  year={2002},
  volume={178},
  pages={177-243},
  url={https://api.semanticscholar.org/CorpusID:59278}
}

@inproceedings{Nelson2003TopologyPC,
  title={Classification of Finite {A}lexander Quandles},
  author={Sam Nelson},
  year={2003},
  booktitle={Proceedings of the
Spring Topology and Dynamical Systems Conference},
pages={245-258},
  url={https://api.semanticscholar.org/CorpusID:16342810}
}

@misc{ YangBaxter,   author =           {Vendramin, L. and Konovalov, O.},   title =            {{YangBaxter},   {Combinatorial   Solutions   for   the                       Yang\texttt{\symbol{45}}Baxter   equation},  {V}ersion                       0.10.7},   month =            {Jul},   year =             {2025},   note =             {GAP package},   howpublished =     {\href      {https://gap-packages.github.io/YangBaxter}                       {\texttt{https://gap\texttt{\symbol{45}}packages.github.io/}\discretionary                       {}{}{}\texttt{YangBaxter}}},   printedkey =       {VK25} }

@article{zbMATH01585085,
 author = {Soloviev, Alexander},
 title = {Non-unitary set-theoretical solutions to the quantum {Yang}-{Baxter} equation.},
 fjournal = {Mathematical Research Letters},
 journal = {Math. Res. Lett.},
 issn = {1073-2780},
 volume = {7},
 number = {5-6},
 pages = {577--596},
 year = {2000},
 language = {English},
 doi = {10.4310/MRL.2000.v7.n5.a4},
 zbMATH = {1585085},
 Zbl = {1046.81054}
}

@article{zbMATH07242365,
 author = {Caranti, A.},
 title = {Bi-skew braces and regular subgroups of the holomorph},
 fjournal = {Journal of Algebra},
 journal = {J. Algebra},
 issn = {0021-8693},
 volume = {562},
 pages = {647--665},
 year = {2020},
 language = {English},
 doi = {10.1016/j.jalgebra.2020.07.006},
 zbMATH = {7242365},
 Zbl = {1485.20006}
}
\end{document}